\documentclass[11pt,twocolumn,reqno]{amsart}
\usepackage[T1]{fontenc}
\usepackage{lmodern}
\usepackage{amsfonts,amssymb,amsmath,amsthm,mathtools}
\usepackage{graphicx}
\usepackage{xcolor,tikz,booktabs,array}
\usepackage{xurl}
\usepackage[font=small,labelfont=bf,justification=raggedright,
  singlelinecheck=false]{caption}
\usetikzlibrary{arrows.meta,positioning,calc}
\usepackage[letterpaper,margin=.72in,top=.75in,bottom=.75in]{geometry}
\usepackage{mathrsfs}
\usepackage{float,subfig}

\usepackage{comment}

\usepackage{tikz}
\usetikzlibrary{arrows.meta,calc,patterns,decorations.text}
\colorlet{Dfill}{blue!25}
\colorlet{Dbdry}{blue!60!black}
\colorlet{rayc}{brown!70!black}
\colorlet{hatchc}{orange!70}

\makeatletter
\renewcommand\section{\@startsection{section}{1}{\z@}%
  {-2.5ex plus -1ex minus -.2ex}{1ex plus .2ex}%
  {\normalfont\normalsize\bfseries}}
\makeatother
\usepackage[hidelinks]{hyperref}
\hypersetup{pdftitle={When Waves Meet Free Boundaries},
  pdfauthor={Pu-Zhao Kow, Mikko Salo and Henrik Shahgholian},
  pdfsubject={Obstacle and Bernoulli problems in scattering}}
\definecolor{Navy}{HTML}{173D59}
\definecolor{Teal}{HTML}{17847B}
\definecolor{Ochre}{HTML}{A66823}
\definecolor{Green}{HTML}{006400}

\newcommand{\R}{\mathbb R}
\newcommand{\Ss}{\mathbb S}

\newcommand{\inc}{\mathrm{inc}}
\newcommand{\tot}{\mathrm{tot}}
\newcommand{\sca}{\mathrm{sc}}

\newcommand{\dS}{\,{\mathrm{d}}S}
\newcommand{\ddiv}{\operatorname{div}}

\usepackage{aliascnt}
\usepackage[nameinlink]{cleveref}

\theoremstyle{plain}
\newtheorem{theorem}{Theorem}

\theoremstyle{definition}
\newaliascnt{definition}{theorem}

\aliascntresetthe{definition}
\crefname{definition}{Definition}{Definitions}

\theoremstyle{definition}
\newaliascnt{question}{theorem}

\aliascntresetthe{question}
\crefname{question}{Question}{Questions}

\theoremstyle{definition}
\newaliascnt{remark}{theorem}

\aliascntresetthe{remark}
\crefname{remark}{Remark}{Remarks}

\theoremstyle{plain}
\newaliascnt{corollary}{theorem}

\aliascntresetthe{corollary}
\crefname{corollary}{Corollary}{Corollaries}

\theoremstyle{plain}
\newaliascnt{lemma}{theorem}

\aliascntresetthe{lemma}
\crefname{lemma}{Lemma}{Lemmas}

\theoremstyle{plain}
\newaliascnt{proposition}{theorem}

\aliascntresetthe{proposition}
\crefname{proposition}{Proposition}{Propositions}

\theoremstyle{definition}
\newaliascnt{example}{theorem}
\newtheorem{example}[example]{Example}
\aliascntresetthe{example}
\crefname{example}{Example}{Examples}

\theoremstyle{definition}
\newaliascnt{assumption}{theorem}

\aliascntresetthe{assumption}
\crefname{assumption}{Assumption}{Assumptions}

\theoremstyle{definition}
\newaliascnt{problem}{theorem}

\aliascntresetthe{problem}
\crefname{problem}{Problem}{Problems}

\theoremstyle{definition}
\newaliascnt{claim}{theorem}

\aliascntresetthe{claim}
\crefname{claim}{Claim}{Claims}

\newtheorem*{definition*}{Definition}
\newtheorem*{proposition*}{Proposition} 
\newtheorem*{remark*}{Remark}
\newtheorem*{example*}{Example}
\newtheorem*{problem*}{Problem}
\newtheorem*{question*}{Question}
\newtheorem*{theorem*}{Theorem}
\newtheorem*{lemma*}{Lemma}
\newtheorem*{corollary*}{Corollary}
\newtheorem*{Acknowledgments*}{Acknowledgments}

\title{When Waves Meet Free Boundaries:\\
  Obstacle and Bernoulli Problems in Scattering}
\date{}

\begin{document}
\twocolumn[{%
  \begin{minipage}{\textwidth}
  \vspace*{.1in}
  {\fontsize{25}{29}\selectfont\raggedright
  When Waves Meet Free Boundaries\par}
  \vspace{.12in}
  {\Large Obstacle and Bernoulli Problems in Scattering\par}
  \vspace{.16in}
  {\large Pu-Zhao Kow$^1$$^2$, Mikko Salo$^3$ and Henrik Shahgholian$^4$\par}
  \vspace{.03in}
  {\tiny $^1$Department of Mathematical Sciences, National Chengchi University, Taipei 116, Taiwan (\texttt{pzkow@g.nccu.edu.tw}) \par}
  \vspace{.03in}
  {\tiny $^2$Kanazawa University, Kakuma, 920-1192 Kanazawa, Japan \par}
  \vspace{.03in}
  {\tiny $^3$Department of Mathematics and Statistics, P.O. Box 35, FI-40014 University of Jyv\"{a}skyl\"{a}, Finland (\texttt{mikko.j.salo@jyu.fi}) \par}
  \vspace{.03in}
  {\tiny $^4$Department of Mathematics, KTH Royal Institute of Technology, SE-10044 Stockholm, Sweden (\texttt{henriksh@kth.se}) \par}
  \vspace{.12in}\hrule\vspace{.2in}
  \end{minipage}
}]
\markboth{Pu-Zhao Kow, Mikko Salo and Henrik Shahgholian}{When Waves Meet Free Boundaries}


\section{Introduction}\label{sec:introduction}

\subsection{Context and motivation}
\begin{figure}
\centering
\includegraphics[width=1.0\linewidth]{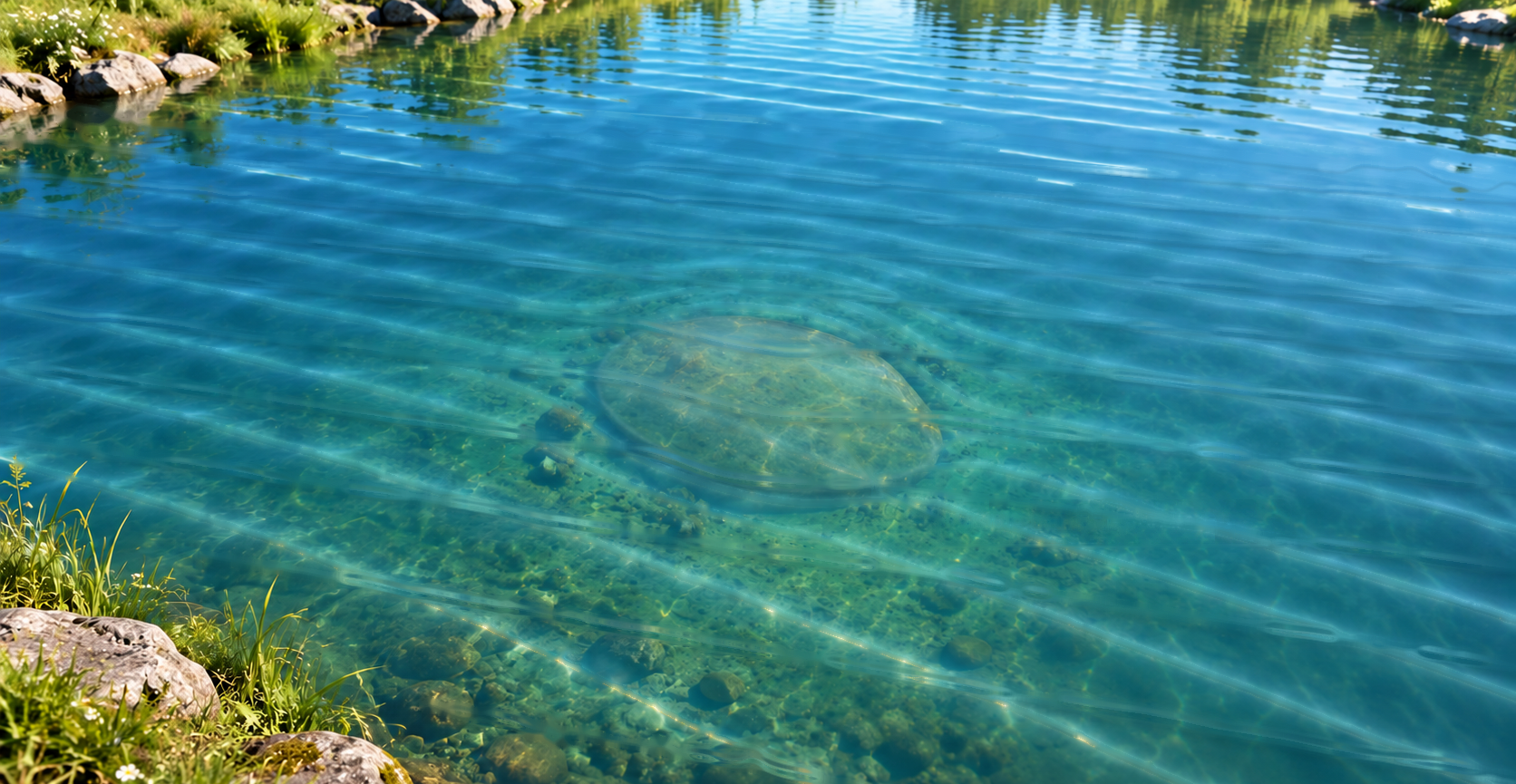}
\captionsetup{width=1.0\linewidth} 
\caption{The pond analogy: an object interacts with a particular incident wave while leaving the exterior wave pattern unchanged. This analogy motivates the scalar model developed below but is not intended as a complete model of water-wave scattering.}
\label{fig:pond_analogy}
\end{figure}

Imagine ripples traveling across a calm pond containing a submerged object (\Cref{fig:pond_analogy}). Typically, the object alters the wave pattern: new ripples are generated, allowing an observer on the shore to detect its presence. Now imagine that outside the region occupied by the object, the ripples remain exactly as they would have been had the object not been there. The wave may behave differently inside the region, yet the observer does not detect any disturbance outside it. Is such a phenomenon possible? And if so, what can it reveal about the shape of the object? 

Mathematically, this phenomenon is known as \emph{non-scattering}. It occurs when an object, referred to as an \emph{inclusion}, produces no detectable scattering for a particular incident wave at a fixed frequency. However, an inclusion that is invisible to one incident wave need not be invisible to another nor at a different frequency. Moreover, the field inside the inclusion may differ from the undisturbed field. 

The surprising connection is to a \emph{free boundary problem} in which the boundary of a region is itself unknown. A familiar example is the boundary of the contact set along which a membrane is touching an obstacle. In scattering, the interface is the boundary of an inclusion. If the scattered wave vanishes outside the inclusion, the interface must satisfy additional boundary conditions. 
This leads to new free boundary problems where both the solution and forcing term may change sign. Remarkably, the non-scattering property can impose regularity on the boundary, potentially ruling out invisibility for inclusions with corners. 

In this note we will explain this phenomenon and the connection to free boundary problems.

\subsection{Mathematical model} 

The above scenario can be modeled using the linear shallow-water equations. 
Consider water of constant undisturbed depth $\mathfrak{h}_{0}$, with surface elevation $\zeta(t,x)$ and depth-averaged velocity $\mathfrak{v}(t,x)$, where $x\in\mathbb{R}^{2}$. Assume that the vertical acceleration has a negligible effect on the pressure, that the wavelength is much larger than the water depth $\mathfrak{h}_{0}$, and that the surface displacement is small compared with the depth. Linearizing the conservation laws for momentum and mass about the state of rest yields 
\begin{equation*}
\partial_{t}\mathfrak{v} + \mathfrak{g}_{0}\nabla\zeta=0 ,\quad \partial_{t}\zeta + \mathfrak{h}_{0}\nabla\cdot \mathfrak{v}=0 \quad \text{in $\mathbb{R}^{2}$,}  
\end{equation*}
where $\nabla$ denotes the gradient with respect to $x\in\mathbb{R}^{2}$, and $\mathfrak{g}_{0}\approx 9.81\,{\rm ms}^{-2}$ denotes the gravitational acceleration at the Earth's surface, see \cite[(2.2.13) and (2.2.14), Section~2.2]{Stoker}. Eliminating\footnote{\tiny Differentiate the mass-conservation equation in time and take the divergence of the momentum equation. Since
$\nabla\cdot \partial_t \mathfrak{v}=-\mathfrak{g}_{0}\Delta\zeta$,
substitution gives $ \partial_t^2\zeta-\mathfrak{g}_{0}\mathfrak{h}_{0}\Delta\zeta=0$,
or equivalently $\rho\,\partial_t^2\zeta-\Delta\zeta=0$, where
$\rho=\frac{1}{\mathfrak{g}_{0}\mathfrak{h}_{0}}$.} 
$\mathfrak{v}$ gives the linear wave equation for $\zeta$: 
\begin{equation}
\rho\partial_{t}^{2}\zeta - \Delta\zeta = 0 \label{eq:model}
\end{equation}
where $\Delta = \partial_{x_1}^2 + \partial_{x_2}^2$ is the Laplacian with respect to $x\in\mathbb{R}^{2}$ and $\rho=1/(\mathfrak{g}_{0}\mathfrak{h}_{0})$. 
The model \eqref{eq:model} also arises in the study of sound and acoustic waves, as well as light and electromagnetic waves. 

Let $\kappa>0$ and consider the ansatz
\begin{equation*}
\zeta(t,x)=e^{-\mathbf{i}\kappa t}u(x),
\end{equation*}
where $\mathbf{i}=\sqrt{-1}$. Substituting this into the wave equation yields
\begin{equation*}
\Delta u+\kappa^{2}\rho u=0.
\end{equation*}
This equation describes a time-harmonic wave with wavenumber $\kappa\sqrt{\rho}>0$, which corresponds to a wavelength of $2\pi/(\kappa\sqrt{\rho})$. In the normalized case $\rho\equiv 1$, it reduces to the classical \emph{Helmholtz equation}.

\subsection{The incident, total, and scattered fields} 

We normalize $\rho = 1$ outside the inclusion, which occupies a bounded domain $D\subset\R^n$, $n\geq2$,
with a connected exterior $\R^n\setminus D$.
Set
\[
  \kappa^2\rho=\kappa^2+q, \qquad q=h\chi_D.
\]
Here $\chi_D$ equals one in $D$ and is zero outside, and $h\in L^\infty(D)$
is a bounded real \emph{contrast}, measuring the change in the material.
In the positive-density model $\kappa^2+h>0$. The formulation 
\[
(\Delta + \kappa^2 + q)u = 0 \text{ in $\mathbb{R}^n$}
\]
makes sense for any potential $q$ supported in $\overline{D}$.

The \emph{incident field} $u^{\inc}$ is the wave that would be present
without the inclusion. 
We take $u^{\inc}\not\equiv0$ and require
\begin{equation}\label{eq:incident}
(\Delta+\kappa^2)u^{\inc}=0\quad\text{in }\R^n.
\end{equation}
For example, $u^{\inc}(x)=e^{\mathbf{i}\kappa x\cdot\omega}$ is a plane wave traveling in the direction $\omega$, where $|\omega|=1$. More general illuminations include the Herglotz waves
\[
u_{g}^{\inc}(x)=\int_{\Ss^{n-1}}e^{\mathbf{i}\kappa x\cdot\omega}g(\omega)\dS(\omega), 
\]
where $\mathbb{S}^{n-1}=\{x\in\mathbb{R}^{n}:|x|=1\}$.

The actual field is the \emph{total field} $u = u^{\tot}$. Their difference
$w=u^{\sca}$ is the \emph{scattered field}:
\[
  u^{\tot}=u^{\inc}+w.
\]
Thus
\begin{equation}\label{eq:scalar-total}
  (\Delta+\kappa^2+q)(u^{\inc}+w)=0
       \quad\text{in }\R^n.
\end{equation}
The scattered wave travels outwards. Mathematically, the outgoing
solution is selected by the Sommerfeld radiation condition
\[
r^{(n-1)/2}(\partial_r w-\mathbf{i}\kappa w)\rightarrow0 \quad \text{as $r=|x|\rightarrow\infty$}
\]
uniformly in direction $\hat{x}=x/|x|$. In particular, 
\[
w(r\hat x)=\frac{e^{\mathbf{i}\kappa r}}{r^{(n-1)/2}}\left(w^\infty(\hat x)+O(r^{-1})\right) \quad \text{as $r\rightarrow\infty$}
\]
up to a conventional dimensional normalization. The function
$w^\infty$ is the \emph{far-field pattern}: it records the outgoing
amplitude and phase in each observation direction $\hat x$.

The \emph{direct scattering problem} is to send in an incident wave $u^{\rm inc}$ and to compute the scattering response $w^{\infty}$ when the scatterer $D$ (and $q$) is known. The \emph{inverse problem}, for a single incident wave $u^{\inc}$, is to determine what this response reveals about an unknown $D$. The extreme case is where the inclusion $D$ is invisible for $u^{\inc}$, and $w^{\infty}$ vanishes identically.

\begin{figure}[htbp]

\begin{tikzpicture}[
    font=\small,
    vsource/.style={fill=red!65!black, draw=black, line width=0.4pt},
    meter/.style={fill=green!45!black, draw=black, line width=0.4pt},
    flow/.style={-{Stealth[length=2.2mm]}, line width=0.9pt},
  ]
  \def\R{1.6}
  \fill[blue!8] (0,0) circle (\R);
  \fill[blue!25]
    (-0.85,0.15) .. controls (-0.7,0.85) and (0.1,0.8) .. (0.25,0.35)
    .. controls (0.4,-0.1) and (-0.95,-0.45) .. cycle;
  \fill[blue!40]
    (0.55,-0.1) .. controls (1.0,0.05) and (1.1,-0.55) .. (0.7,-0.65)
    .. controls (0.35,-0.75) and (0.25,-0.25) .. cycle;
  \draw[line width=1.8pt, orange!85!black] (0,0) circle (\R);

  \node[align=center, font=\footnotesize] at (-0.3,0.3) {unknown\\[-1pt] $\sigma(x)$};
  \node at (0.0,-1.0) {$\operatorname{div}(\sigma\nabla U)=0$};
  \node at (-0.95,0.95) {$\Omega$};

  \foreach \a in {30,90,...,330}{
    \filldraw[vsource, rotate=\a] (\R-0.05,-0.11) rectangle (\R+0.12,0.11);
  }
  \foreach \a in {0,60,...,300}{
    \begin{scope}[rotate=\a]
      \filldraw[meter] (\R-0.04,-0.1) -- (\R-0.04,0.1) -- (\R+0.24,0) -- cycle;
    \end{scope}
  }

  \draw[flow, red!75!black] (150:\R+0.65) -- (150:\R+0.2);
  \node[red!75!black, anchor=east, align=right]
    at (150:\R+0.7) {apply\\ voltage $F$};

  \draw[flow, green!45!black] (60:\R+0.32) -- (60:\R+0.7);
  \node[green!45!black, anchor=south west, align=left, inner sep=1pt]
    at (60:\R+0.7) {measure\\ $\sigma\nabla U\cdot\nu$};

  \node[orange!85!black, anchor=east, align=right]
    at (210:\R+0.2) {data on\\ $\partial\Omega$ only};

  \draw[flow, dashed, blue!60!black] (345:\R+0.55) -- (0.75,-0.35);
  \node[blue!60!black, anchor=west, align=left]
    at (345:\R+0.55) {reconstruct\\ $\sigma$ inside};

  \node[anchor=north] at (0,-\R-0.35)
    {\textcolor{orange!85!black}{data $F \mapsto \sigma\nabla U\cdot\nu|_{\partial\Omega}$}
     \;$\Longrightarrow$\;
     \textcolor{blue!60!black}{reconstruct $\sigma$ in $\Omega$}};
\end{tikzpicture}

\captionsetup{width=1.0\linewidth} 
\caption{Schematic of electrical impedance tomography: voltages $F$ are applied and currents $\sigma\nabla U\cdot\nu$ are measured only on $\partial\Omega$, and the aim is to recover the conductivity $\sigma$ inside $\Omega$.}
\label{fig:eit}
\end{figure}
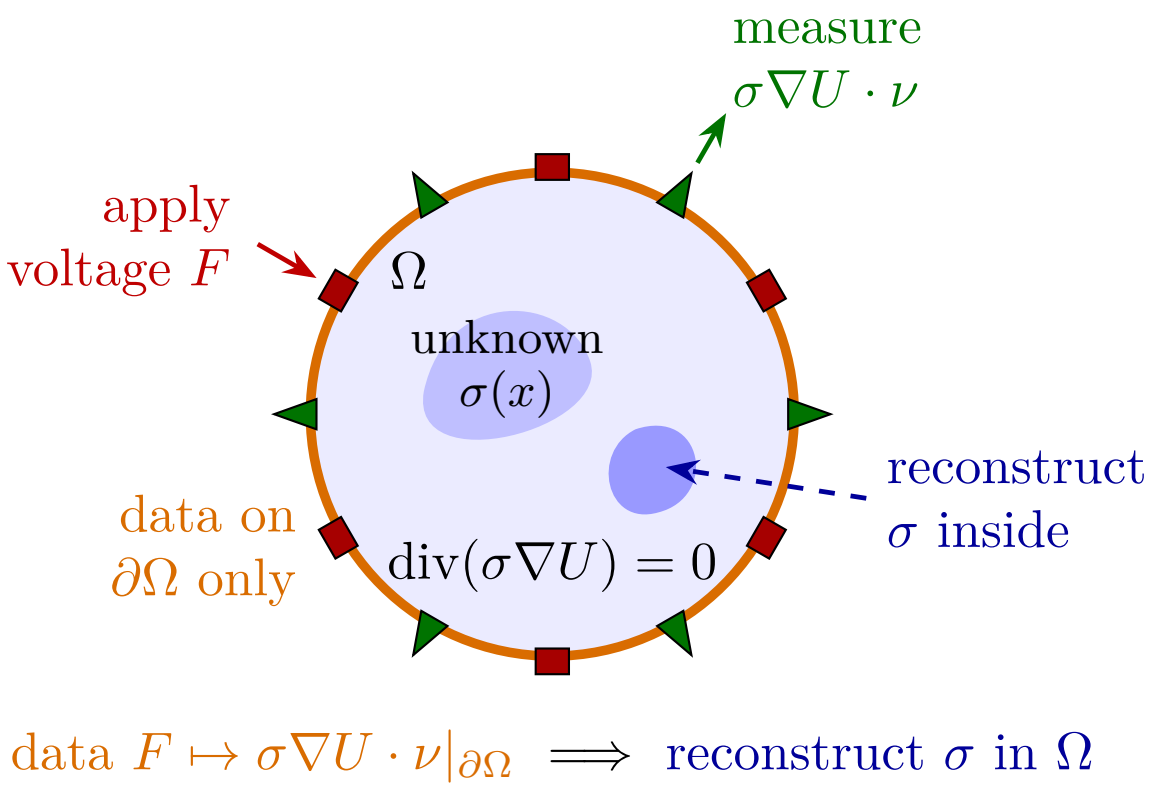

\subsection{Connection to Calder\'on's inverse problem}

Our question is closely related to electrical imaging and Calder{\'o}n's inverse problem \cite{FSU25}. Consider an electrically conducting object occupying a bounded domain $\Omega \subset \mathbb{R}^n$. The goal is to recover its interior properties from electrical measurements taken at the boundary (\Cref{fig:eit}). For applications in medical imaging, we refer the reader to \cite{AdlerHolder2021}.

If we impose a voltage $F$ on the boundary, the resulting potential $U$ solves the \emph{conductivity equation} 
\[
\mathrm{div}(\sigma \nabla U) = 0 \text{ in $\Omega$}, \quad U|_{\partial \Omega} = F.
\]
Here $\sigma(x)$ is a positive function that describes the electrical conductivity inside the object. Given the boundary voltage $F$, we can measure the current $\sigma \nabla U \cdot \nu|_{\partial \Omega}$ where $\nu$ is the outer unit normal to $\partial \Omega$.

If $\sigma$ is smooth enough, substituting $U = \sigma^{-1/2} u$ reduces the conductivity equation to 
\[
(\Delta + q) u = 0 \text{ in $\Omega$}, \quad u|_{\partial \Omega} = f.
\]
If $\sigma=1$ near $\partial\Omega$, then the boundary measurement corresponding to $f$ is the normal derivative $\nabla u \cdot \nu|_{\partial \Omega}$. This equation is just \eqref{eq:scalar-total} with $\kappa=0$ and $q = -\sigma^{-1/2} \Delta(\sigma^{1/2})$.

As before, if the medium is homogeneous outside an inclusion $D$,
we consider a potential $q=h\chi_D$. We write the solution as
$u=v+w$, where $v$ solves
\[
\Delta v=0 \text{ in $\Omega$}, \quad v|_{\partial\Omega}=f.
\]
Since $u$ and $v$ have the same boundary value, $w=0$ on
$\partial\Omega$. We regard $v$ as an \emph{incident wave} and
measure the ``scattering response''
$\nabla w\cdot\nu|_{\partial\Omega}$. This version of the
Calder\'on problem uses the response to a single boundary input
$f$, rather than using infinitely many measurements.

An inclusion $D$ is invisible for $v$ when
$\nabla w\cdot\nu|_{\partial\Omega}=0$.
This is the bounded domain analogue of a vanishing far field
pattern: for the prescribed boundary input $f$, the measured
normal derivative of $u$ is identical to that of the undisturbed
field $v$, so the inclusion cannot be detected by this measurement.

\section{Invisibility creates a free boundary}\label{sec:obstacle-reduction}

Next we explain how invisible scattering inclusions create free
boundaries.

\subsection{Obstacle type problems}\label{sec:obstacle}

The first step is a uniqueness theorem. Assume that
$\R^n\setminus\overline D$ is connected. If an outgoing Helmholtz wave
has zero far-field pattern, Rellich's lemma\footnote{An outgoing
solution of the homogeneous Helmholtz equation outside a ball
vanishes identically there if its far-field pattern is zero,
see \cite[Chapter~2]{ColtonKress2019}.}
makes it zero outside a large ball. Unique continuation\footnote{A
solution of the Helmholtz equation that vanishes on a nonempty open
subset of a connected domain must vanish throughout that domain.}
then propagates that vanishing throughout the exterior of $D$. Thus
\[
w^\infty=0
\quad\text{if and only if}\quad
w=0 \text{ in } \R^n\setminus\overline D.
\]
The actual and undisturbed waves therefore agree everywhere outside
the inclusion: their difference is confined to $\overline D$.
By contrast, a scattered field with a nonzero far-field pattern
cannot vanish outside any large ball.

Subtracting \eqref{eq:incident} from \eqref{eq:scalar-total} gives
\begin{equation}\label{eq:scalar-difference}
 (\Delta+\kappa^2+h\chi_D)w=-hu^{\rm inc}\chi_D, 
\end{equation}
and both $w$ and its gradient vanish on the exterior, so
\begin{equation}\label{eq:clamped}
w=0,\quad \nabla w=0\quad\text{on }\partial D.
\end{equation} 
Near a boundary point where the contrast is continuous
and nonzero, these statements can be combined as
\begin{equation}\label{eq:no-sign}
 \Delta w=f\chi_{\{w\ne0\}},\quad
 f=-hu^{\rm inc}-(\kappa^2+h)w, 
\end{equation}
provided that $|h|$ is locally bounded below. 
The region on which the forcing is applied is described using the
unknown function itself. This is a characteristic form of
an obstacle type free boundary problem.

There is a small qualification: $D$ and $\{w\neq0\}$ agree here only \emph{up to a set of measure zero}, not necessarily pointwise. Indeed, the first and second weak derivatives of $w$ vanish almost everywhere on its zero set. Consequently, \eqref{eq:scalar-difference} implies that $hu^{\rm inc}=0$ almost everywhere on $D\cap\{w=0\}$. Since $|h|$ is locally bounded below and a nontrivial analytic Helmholtz solution has a zero set of measure zero, it follows that $D\cap\{w=0\}$ has measure zero. Nevertheless, interior nodal points may still occur.

We refer to \eqref{eq:no-sign} as a \emph{no-sign obstacle structure}, since the scattered field is not required to be nonnegative. It is enough to assume that the functions are real valued. In fact, for complex valued waves, we can split the functions to real and imaginary parts and use results for real valued functions.

\subsection{Bernoulli type problems}\label{sec:Bernoulli}

So far the highest order operator has been the Laplacian. A more general
scalar wave model is
\[
  \rho(x)\,\partial_t^2p-\ddiv(A(x)\nabla p)=0.
\]
The time-harmonic substitution used in \Cref{sec:introduction} gives
\begin{equation*}
  \ddiv(A\nabla u)+\kappa^2\rho u=0.
\end{equation*}
The matrix $A$ acts on the first derivatives inside the divergence,
and therefore changes the coefficients of the second derivatives,
or the \emph{principal part}. This is a scalar equation; general
elastic and electromagnetic systems require additional structure.
Inside $D$, let $A$ be real symmetric, uniformly elliptic, and Lipschitz
up to the boundary, and let $\rho$ be bounded and positive. Outside $D$,
we use the background coefficients. In all of $\R^n$ we write
\[
  \widetilde A={\rm Id}+(A-{\rm Id})\chi_D,
  \quad\widetilde\rho=1+(\rho-1)\chi_D.
\]
The total field solves
\begin{equation*}
  \ddiv(\widetilde A\nabla u^{\tot})
      +\kappa^2\widetilde\rho u^{\tot}=0.
\end{equation*}
Uniform ellipticity means that for a constant $\lambda>0$,
\[
 \lambda|\xi|^2\leq\xi\cdot A(x)\xi
              \leq\lambda^{-1}|\xi|^2.
\]
Although this is usually called the anisotropic setting, it includes
scalar matrices $A=a{\rm Id}$ whose jump at the interface already changes the
transmission law.

Assume again that the scattered field $w=u^{\tot}-u^{\inc}$ vanishes outside
$D$. In the interior,
\begin{subequations} \label{eq:anisotropic-scattering}
\begin{equation}
\begin{aligned} 
&\ddiv(A\nabla w)+\kappa^2\rho w \\
&\quad =-\ddiv((A-{\rm Id})\nabla u^{\inc})-\kappa^2(\rho-1)u^{\inc}.
\end{aligned} 
\end{equation}
Continuity of the field gives $w=0$ on $\partial D$. Continuity of
conormal flux gives a different second condition:
\begin{equation}\label{eq:anisotropic-boundary}
w=0 ,\quad \nu\cdot A\nabla w=\nu\cdot({\rm Id}-A)\nabla u^{\inc} \quad \text{on $\partial D$.} 
\end{equation}
\end{subequations} 
On a Lipschitz boundary these conditions are initially understood as trace and weak conormal conditions. 

The anisotropic non-scattering problem \eqref{eq:anisotropic-scattering} can then be reformulated as a coupled obstacle-type and Bernoulli-type free boundary problem of the form 
\begin{subequations} \label{eq:bernoulli-general}
\begin{equation}
\scalebox{0.8}{$\left\{\begin{aligned}
& (\nabla\cdot \tilde{A}(x)\nabla + \kappa^{2}\tilde{\rho}(x))w = f\chi_{D} + g\lfloor_{\partial D} && \text{in $\mathbb{R}^{n}$,} \\ 
& w|_{\mathbb{R}^{n}\setminus\overline{D}}=0, 
\end{aligned}\right. $} \label{eq:bernoulli-first}
\end{equation} 
where 
\begin{equation}
\begin{aligned}
f &= -(\nabla\cdot(A(x)-{\rm Id})\nabla+h)u^{\inc}, \\
h &=\kappa^{2}(\rho(x)-1)\chi_{D}, \\
g &= \nu\cdot(A-{\rm Id})\nabla u^{\inc}, 
\end{aligned} \label{eq:bernoulli-mix}
\end{equation} 
\end{subequations}
and $g\lfloor_{\partial D}$ is the distribution given by 
\begin{equation*}
(g\lfloor_{\partial D})(\phi) := \int_{\partial D} g\phi\,\dS  
\end{equation*}
for all $\phi\in C_{c}^{\infty}(\mathbb{R}^{n})$. 
Here $\nu$ is the outward unit normal to $\partial D$; condition \eqref{eq:anisotropic-boundary} does not depend on this choice, but the sign of $g$ in \eqref{eq:bernoulli-mix} does.

\subsection{Background and previous work}

Obstacle and Bernoulli problems have a long history in free boundary
theory, see \cite{PSU12FreeBoundary} and references therein. The
connection between inverse scattering and free boundary problems
was developed more recently in \cite{CakoniVogelius,SS21}, although
a related connection had already appeared in Calder\'on's inverse
conductivity problem \cite{AlessandriniIsakov1996}. Earlier approaches
to non-scattering phenomena used exponentially growing solutions
\cite{BL, BPS} and the analysis of corner domains \cite{EH18scattering}.
For further developments, see the survey \cite{CV26Survey}.

The connection with free boundary theory has subsequently been
developed in several directions, including anisotropic media,
vanishing contrasts, and relations to quadrature domains and the Pompeiu problem
\cite{CVX,HV26,KLSS24, KSS24,KSS26,SS25}.

A major distinction is that many classical free boundary problems
require sign conditions on the solution or the right-hand side.
Such information is generally absent in scattering problems, where
the solutions may be complex valued and, even in the real valued
case, both the solution and the right-hand side may change sign.
Moreover, different terms in the equation may vanish to different
orders at points of the interface. The examples and results below
illustrate some of the geometric consequences of these differences.

\section{Examples}

Next we illustrate the non-scattering phenomenon via examples.

\subsection{Balls can be invisible \texorpdfstring{\cite[Section 8.4]{ColtonKress2019}}{ }}

Let $D = B_1$ be the unit ball in $\R^n$ and  $\kappa > 0$. Consider a \emph{constant} contrast $h \neq 0$ in $B_1$. We look for an incident wave solving $(\Delta + \kappa^2) u^{{\rm inc}} = 0$ in $\R^n$, and a total wave $u = u^{{\rm tot}}$ solving 
\begin{gather*}
(\Delta + \kappa^2 \sigma^2) u = 0 \text{ in $B_1$}, \\
u|_{\partial B_1} = u^{{\rm inc}}|_{\partial B_1}, \ \partial_{r} u|_{\partial B_1} = \partial_{r} u^{{\rm inc}}|_{\partial B_1},
\end{gather*}
where $\sigma \neq 1$ is a constant with $\kappa^2 \sigma^2 = \kappa^2 + h$. If this holds, the inclusion $B_1$ with contrast $h$ is invisible for the incident wave $u^{\rm inc}$.

We take $u^{\rm inc}$ to be radial. Expressing $\Delta$ in polar coordinates, we have 
\[
(\partial_r^2 + \frac{n-1}{r} \partial_r + \kappa^2) u^{\rm inc}(r) = 0.
\]
Substituting $u^{\rm inc} = r^{-m} v(r)$ with $m=n/2-1$, this reduces to the Bessel equation. The only solution that is smooth near $0$ is a multiple of 
\[
u^{\rm inc}(r) = r^{-m} J_m(\kappa r),
\]
where $J_m$ is the Bessel function.

Next we consider the equation for $u$. A smooth radial solution in $B_1$ is of the form 
\[
u = a r^{-m} J_m(\sigma \kappa r)
\]
for some constant $a$. Matching $u$ and $u^{\rm inc}$ on $\partial B_1$ gives 
\[
a J_m(\sigma \kappa) = J_m(\kappa),
\]
whereas matching the normal derivatives on $\partial B_1$ gives 
\[
a(\sigma \kappa J_m'(\sigma \kappa) - m J_m(\sigma \kappa)) = \kappa J_m'(\kappa) - m J_m(\kappa).
\]
Combining these with $J_m' = \frac{m}{r} J_m - J_{m+1}$ yields the compatibility condition 
\begin{equation} \label{comp_cond}
\sigma J_m(\kappa) J_{m+1}(\sigma \kappa) -  J_m(\sigma \kappa) J_{m+1}(\kappa) = 0.
\end{equation}
Thus the ball 
is invisible for frequencies $\kappa$ such that \eqref{comp_cond} holds.

Now if $n=3$, $J_{m}$ and $J_{m+1}$ can be expressed with sines and cosines. For any fixed $\sigma \neq 1$ it can be checked that \eqref{comp_cond} has infinitely many zeros $\kappa \to \infty$. For any such frequency $\kappa$, the ball is invisible with respect to $u^{\rm inc}$.

More generally, consider any inclusion $D$ that has real-analytic boundary and $\R^n \setminus \overline{D}$ is connected. It was proved in \cite{SS21} that for most frequencies $\kappa$, there is a contrast $h$ (not necessarily positive) such that $D$ is invisible for some incident wave.

\subsection{Non-scattering domains with boundary cusps\label{sec:cusps}}

We next present several examples of non-scattering domains in $\mathbb{R}^{2}\cong\mathbb{C}$ related to obstacle type problems.
In \cite{KLSS24}, it is shown that every domain $D=\varphi(B_{1})$, where $\varphi$ is a nice one-to-one map of the unit disc, can be made invisible for some incident field at sufficiently small frequencies $\kappa>0$. These examples have cuspidal free boundaries and they illustrate basic forms of geometric degeneracy: near a cusp, the free boundary may approach itself tangentially, causing the usual picture of a smooth hypersurface to break down. 

\begin{example}\label{exa:cardioid}
Let $\varphi(z)=z+\frac{1}{2}z^{2}$ and $D=\varphi(B_{1})$. $D$ is a cardioid whose boundary is smooth except at the point $\varphi(-1)=-1/2$ where it has an inward cusp. Similarly, if $\varphi(z)=z+\frac{1}{m}z^{m}$ for integer $m\ge2$, then $D$ has $m-1$ inward cusps. 
\end{example}

\begin{figure}[H]
\centering 
\includegraphics[width=0.43\linewidth]{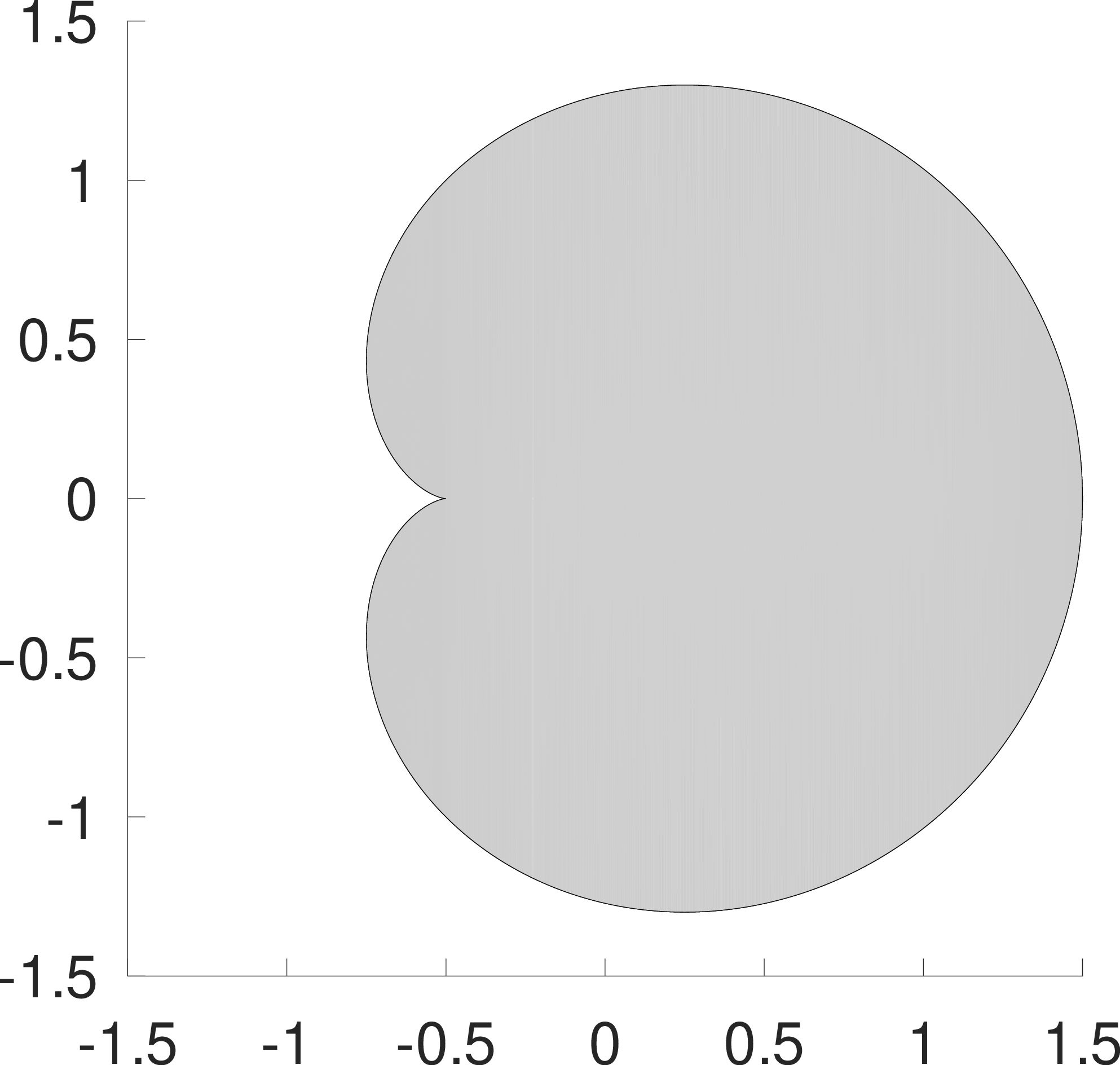}
\includegraphics[width=0.43\linewidth]{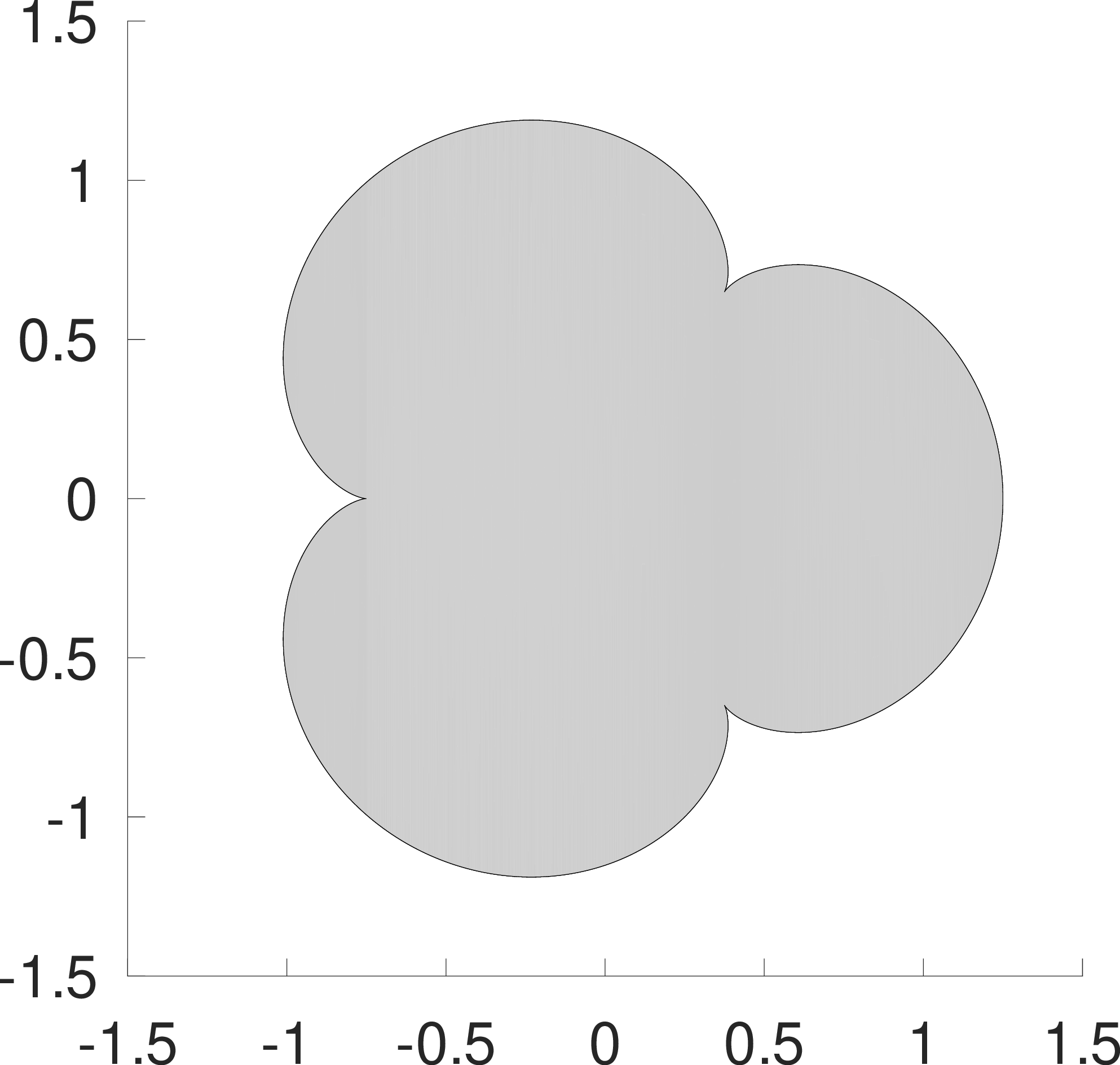} 
\captionsetup{width=1.0\linewidth} 
\caption{\label{fig:cardioid} Plot of \Cref{exa:cardioid} using GNU Octave. \\ Left: $m=2$. Right: $m=4$.} 
\end{figure}		

\begin{example}\label{exa:curve-cusps}
Let $\varphi(z) = (z-1)^{2} - (1 - \frac{\mathbf{i}}{2} ) (z-1)^{3}$ and $D = \varphi(B_{1})$. 
The domain $D$ resembles a cardioid, but features an inward-curving cusp whose geometry prevents $\partial D$ from being locally representable as the graph of a function near the cusp. 
\end{example}

\begin{figure}[H]
\centering 
\includegraphics[width=0.43\linewidth]{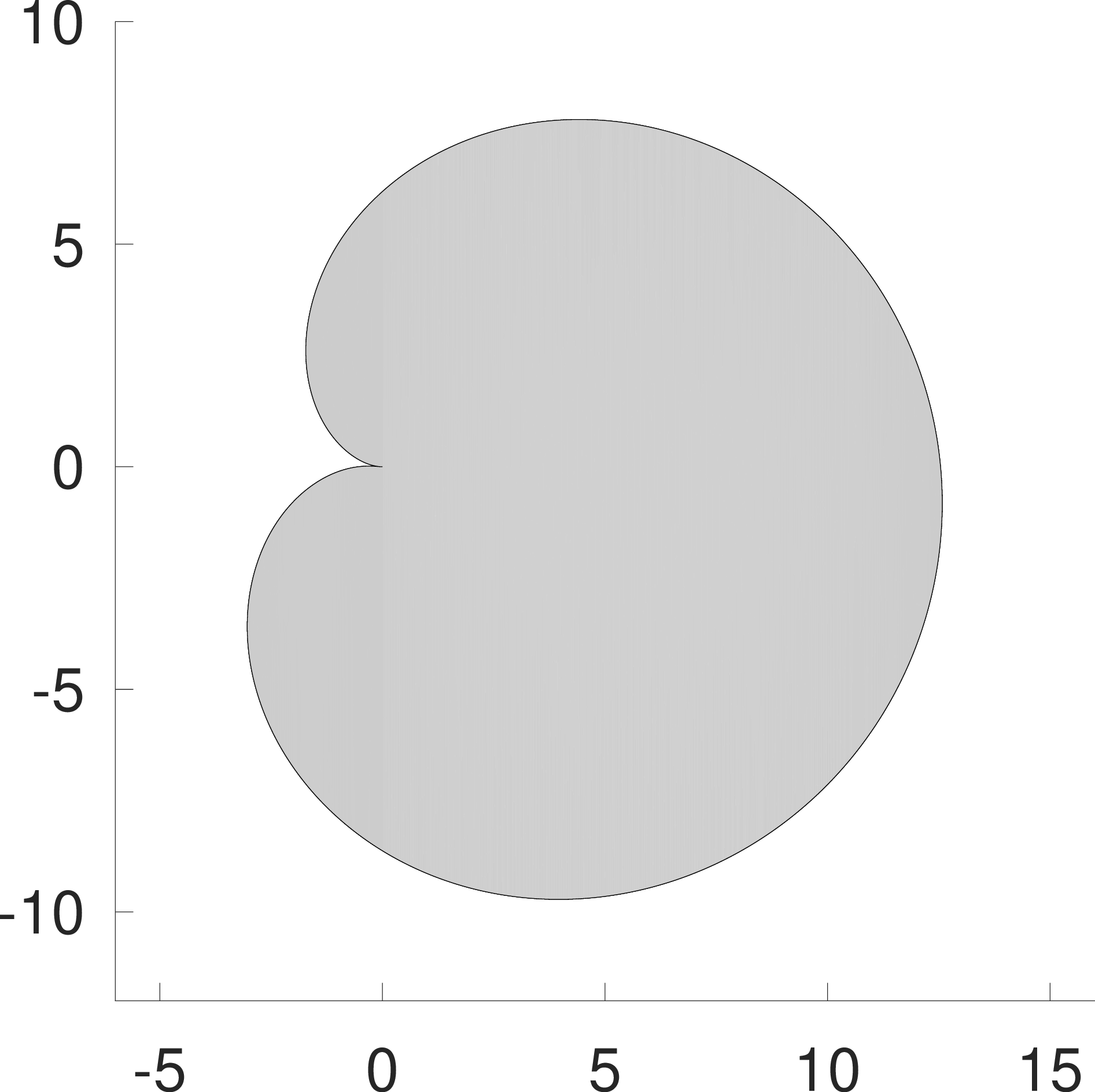} 
\includegraphics[width=0.43\linewidth]{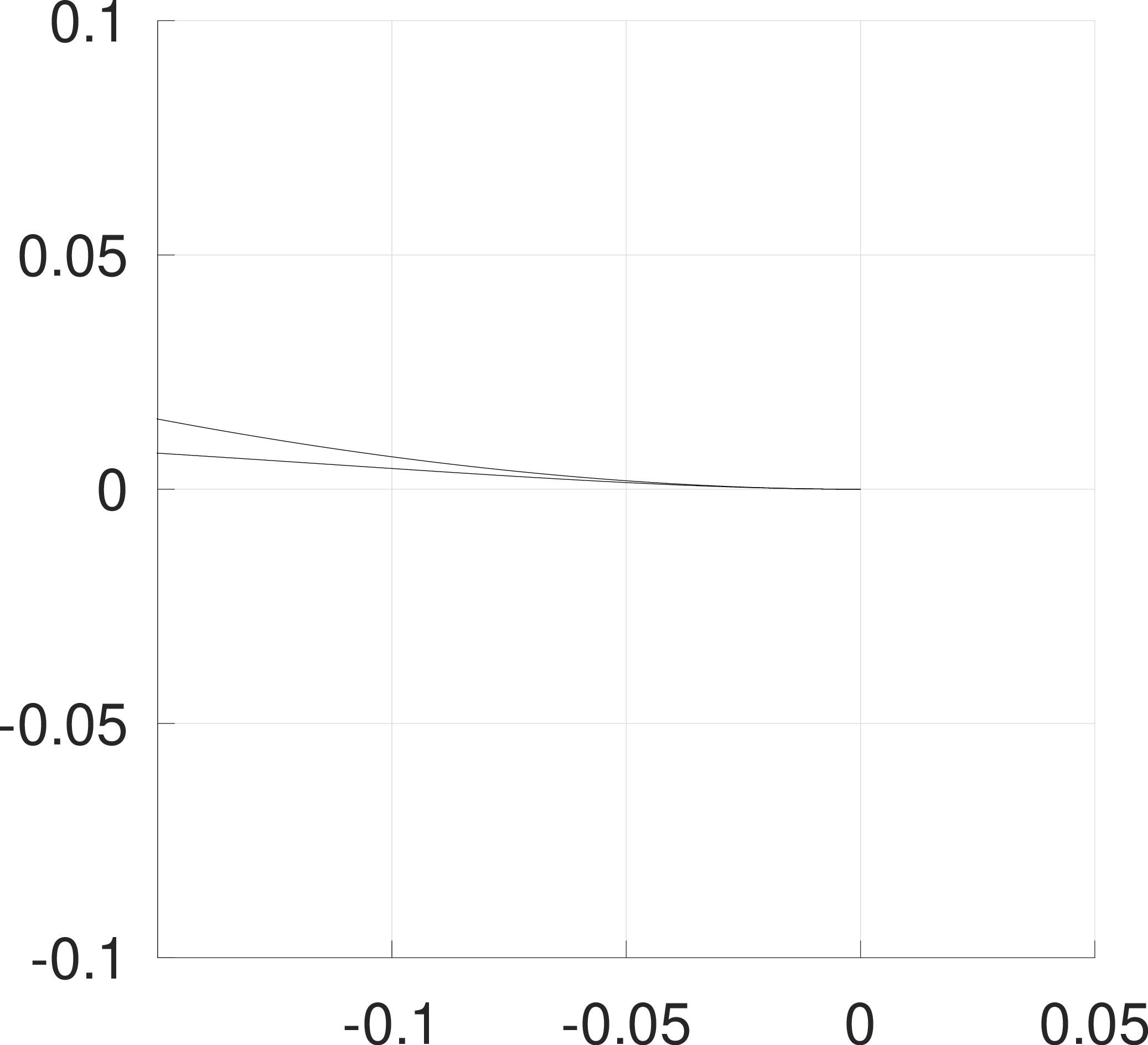}
\captionsetup{width=1.0\linewidth} 
\caption{\label{fig:curve-cusps} Plot of \Cref{exa:curve-cusps} using GNU Octave. \\ Left: Global view. Right: Near the cusp.}
\end{figure}

\subsection{An invisible corner \texorpdfstring{\cite{CVX, KSS24}}{ }} \label{sec:corner} 

\begin{figure}[H]

\includegraphics[width=\linewidth]{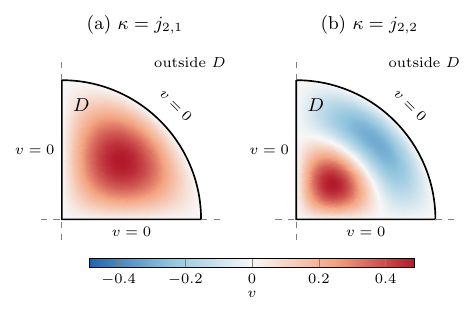}

\captionsetup{width=1.0\linewidth} 
\caption{Plot of the function defined in \eqref{eq:v-bessel} with $m=2$, $\ell=1$ and $\omega=\pi/2$, where $j_{m,k}$ denotes the $k$-th positive zero of the Bessel function $J_m$.}
\label{fig:sector}
\end{figure}

Unlike for the obstacle problem case, the Bernoulli problem may admit invisible corners with opening angles in $\pi\mathbb{Q}$. We now present examples illustrating this phenomenon. Consider the planar sector 
\begin{equation*}
D=\left\{(r,\theta):0<r<1,\ 0<\theta<\omega:=\frac{\ell\pi}{m}\right\},
\end{equation*}
where $m\geq2$, $1\leq\ell<2m$ are integers and $\ell\ne m$.
Let $\kappa$ be a positive zero of the Bessel function $J_m$, and define
\begin{equation}
v(re^{\mathbf{i}\theta})=J_m(\kappa r)\sin(m\theta). \label{eq:v-bessel}
\end{equation}
Then $v$ satisfies the Helmholtz equation $(\Delta+\kappa^{2})v=0$ in $\mathbb{R}^{2}$. 
By construction, $v$ vanishes on both radial sides of $D$, since $\sin(m\omega)=\sin(\ell\pi)=0$, and on the circular arc, since $J_m(\kappa)=0$. Thus, $v=0$ on the entire boundary $\partial D$, see \Cref{fig:sector}.  

Near the vertex, the Bessel expansion gives
\begin{equation*}
v(re^{\mathbf{i}\theta})=\frac{\kappa^m}{2^m m!}\,r^m\sin(m\theta) +O(r^{m+2}). 
\end{equation*}
Consequently, $|\nabla v|=O(r^{m-1})$. 
In the special case of a right angle (corresponding to $m=2$, $\ell=1$), the leading-order term is a nonzero multiple of $r^2\sin(2\theta)=2x_1x_2$. 

To make $D$ invisible, fix $a>0$ with $a\neq 1$, and let the medium in $D$ be $A = a{\rm Id}$ and $\rho = a$, with the background coefficients outside $D$. Take $u^{\rm inc}=v$ and define 
\begin{equation*}
u^{\rm tot} = \left\{\begin{aligned}
& v/a, && \text{in $D$,} \\ 
& v, && \text{in $\mathbb{R}^2\setminus D$.}
\end{aligned}\right. 
\end{equation*} 
We have 
\begin{equation*}
{\rm div}\left(a\nabla u^{\rm tot}\right) + \kappa^2 a u^{\rm tot} = (\Delta+\kappa^2)v = 0 \quad \text{in $D$.} 
\end{equation*}
On $\partial D$ the field is continuous because $v|_{\partial D}=0$, and the conormal flux is continuous because $a\,\partial_\nu(v/a) = \partial_\nu v$. Hence the scattered field $w = u^{\rm tot}-v$ vanishes outside $D$, while $w = (a^{-1}-1)v \not\equiv 0$ inside $D$.
In the notation of \eqref{eq:bernoulli-general}, 
\begin{equation*}
f\equiv0 \quad\text{and}\quad g = (a-1)\partial_\nu v, 
\end{equation*}
so this is a pure Bernoulli-type problem. All corners of $D$ (the vertex, with opening angle $\ell\pi/m$, and the two right angles where the arc meets the radii) have opening angles in $\pi\mathbb{Q}$.

\section{Methods and results}

\subsection{The blow-up method}

To explain the main tool, we leave scattering aside for a moment and consider the classical no-sign obstacle problem
\[
\Delta u = f\chi_D \ \text{in } B_2, \quad u = |\nabla u|=0 \ \text{in } B_2\setminus D,
\]
where $f$ is real valued and H{\"o}lder continuous, $f(0)\neq 0$, and $0\in\partial D$. We want to know what $\partial D$ looks like near the boundary point $0$.

The idea of the blow-up method is to look at the solution under a microscope. We zoom in at the origin with magnification $1/r$ and rescale the values of $u$ so that what we see neither shrinks to zero nor becomes infinite. The right rescaling here is quadratic:
\[
u_r(x) = \frac{u(rx)}{r^2}.
\]
This choice works because of two estimates that together form the
backbone of the theory \cite{PSU12FreeBoundary}.
First, \emph{optimal regularity}: $u$ has bounded second derivatives, so it grows at most quadratically from the free boundary.
Second, \emph{nondegeneracy}: since $f(0)\neq 0$, the function cannot be too flat. More precisely, for sufficiently small $r$,
\[
cr^2\leq \sup_{B_r} |u|\leq Cr^2.
\]
Together with the $C^{1,1}$ regularity of $u$, these estimates ensure that the rescaled functions $u_r$ converge locally in $C^1$ along a subsequence as $r\to 0$, and that the limit is not zero. The limit $u_0$ is called a \emph{blow-up}. It solves the same problem in all of $\mathbb{R}^n$, but with constant data:
\[
\Delta u_0 = f(0)\chi_{D_0}, \quad D_0=\{|u_0|+|\nabla u_0|>0\}.
\]

The next step is to show that blow-ups are \emph{homogeneous of degree two}: zooming in further on $u_0$ does not change it.
This follows from a Weiss type monotonicity formula \cite{Ou1994,Weiss}.
It involves a scale-dependent energy that is monotone in $r$ for constant data and almost monotone for H{\"o}lder continuous data.
Homogeneity is a strong constraint.
It turns $D_0$ into
a cone, and it turns a problem about an unknown set into a problem
about which cones can carry such a solution.

The next step is to classify these homogeneous solutions. When the complement of $D$ satisfies a suitable quantitative thickness condition at the origin (for example, when $D$ is Lipschitz, so its exterior contains a cone), the only possible blow-ups are half space solutions
\[
  u_0(x) = \frac{f(0)}{2}\,\left((x\cdot e)_+\right)^2
\]
for some unit vector $e$.
In the plane this rules out
corners directly: if $\partial D$ has a well defined tangent sector at $0$, its opening angle must be $\pi$.
This corresponds to Case~1 of \Cref{thm:classification} below, where $H$ is a nonzero constant.

The passage from the classification of blow-ups to local regularity of the free boundary is a further and essential step. In the classical obstacle setting, under suitable hypotheses, quantitative estimates at smaller scales allow one to establish local regularity; see \cite{PSU12FreeBoundary}.

In the scattering problems of \Cref{sec:non-scattering} we follow a similar strategy, but the natural scaling now depends on the orders of vanishing of the incident field and the material contrasts. In addition, the Bernoulli term on $\partial D$ may survive in the limiting problem. We discuss the resulting limiting equations below.

\subsection{Non-scattering domains with corners\label{sec:non-scattering}}

We now restrict our attention to non-scattering domains with Lipschitz boundaries, thereby excluding the cuspidal examples discussed in \Cref{sec:cusps}. We next outline our free boundary approach. 

Let $x_0=0$ be a boundary point (without loss of generality). Consider the scattered field $w$ solving \eqref{eq:bernoulli-first}--\eqref{eq:bernoulli-mix}. We assume that, in a neighborhood of $x_{0}=0$, the quantities $u^{\rm inc}$, $A-{\rm Id}$ and $\rho-1$ admit the following expansions in $\overline{D}$: 
\begin{equation*}
\begin{aligned}
u^{\rm inc} &= H + R^{(m)}, \\ 
A-{\rm Id} &= B + R^{(b)}, \\ 
\rho-1 &=\eta + R^{(p)}, 
\end{aligned}
\end{equation*}
where $H,B,\eta$ are homogeneous polynomials of degree $m$, $b$ and $p$, and $H$ is harmonic, since $u^{\rm inc}$ solves $(\Delta+\kappa^{2})u^{\rm inc}=0$. 
This requires more regularity than in \Cref{sec:Bernoulli}: we assume that $A$ and $\rho$ are of class $C^{k,\alpha}(\overline{D}\cap B_\delta)$ for some $k$ large enough (e.g.\ $k \ge \max\{b, p\}$). Here $R^{(j)}$ denotes a remainder with $|R^{(j)}(x)|$ decaying faster than $|x|^j$ as $x \to 0$.

We wish to insert the above expansions in \eqref{eq:bernoulli-mix}. Observe that 
\begin{equation*}
\begin{aligned}
\deg(\nabla\cdot B\nabla H) &= m+b-2, \quad \text{if $\nabla\cdot B\nabla H\not\equiv0$,} \\ 
\deg(\kappa^{2}\eta H) &= m+p. 
\end{aligned}
\end{equation*}
Thus in a neighborhood of $0$, the following expansions in \eqref{eq:bernoulli-mix} hold in $\overline{D}$: 
\begin{equation*}
\begin{aligned}
f &= -\nabla\cdot B\nabla H + R^{(f)}, & \text{if $b < p+2$}, \\ 
f &= -\kappa^2 \eta H + R^{(f)}, & \text{if $b > p+2$}, \\ 
g &= \nu\cdot B\nabla H + R^{(g)}, & 
\end{aligned} 
\end{equation*}
where $R^{(f)}$ and $R^{(g)}$ vanish at $0$ to higher orders than the corresponding leading-order terms, respectively. We can now distinguish several cases, as discussed in \Cref{sec:big-b,sec:small-b,sec:critical-b} below. 

\subsubsection{The case $b > p+2$: obstacle problem\label{sec:big-b}}

We introduce the blow-up sequence at $x_0=0$ by setting
\begin{equation*}
u_r(x) = \frac{w(rx)}{r^{m+p+2}}.
\end{equation*}
Formally passing to the limit as $r\rightarrow 0_+$, we expect $u_r$ to converge to a homogeneous
function $v$ of degree $m+p+2$ satisfying the blow-up equation 
\begin{equation*}
\Delta v = -\kappa^{2}\eta H\chi_{\{v\neq 0\}}. 
\end{equation*}
This is an obstacle-type problem of the form \eqref{eq:no-sign}, now with the homogeneous right hand side $-\kappa^2\eta H$ of degree $m+p$; the
zero-order term $(\kappa^2+h)w$ disappears in the limit.

\subsubsection{The case $0 \le b < p+2$: Bernoulli problem\label{sec:small-b}} 

\begin{figure}[H]

\begin{tikzpicture}[
  >={Stealth[length=2.2mm]},
  bd/.style={very thick, black},
  nrm/.style={->, thick, red!75!black}
]
\def\Rl{2.6}   
\def\Rc{3.7}   
 
\fill[pattern=north east lines, pattern color=orange!55]
  (0,0) -- (30:\Rc) arc (30:135:\Rc) -- cycle;
 
\begin{scope}
  \begin{pgfinterruptboundingbox}\clip (0,0) circle (\Rl);\end{pgfinterruptboundingbox}
  \fill[blue!30, opacity=0.8]
    (0,0) .. controls (30:0.7) and (1.3,1.0) .. (1.6,2.6)
       -- (1.6,3.2) -- (-2.3,3.2) -- (-2.3,2.4)
       .. controls (-2.6,1.0) and (135:0.7) .. (0,0) -- cycle;
  \draw[bd, blue!60!black] (0,0) .. controls (30:0.7) and (1.3,1.0) .. (1.6,2.6);
  \draw[bd, blue!60!black] (0,0) .. controls (135:0.7) and (-2.6,1.0) .. (-2.3,2.4);
\end{scope}
\draw[gray, dash pattern=on 1pt off 2pt] (54.9:\Rl) arc (54.9:144.9:\Rl);
 
\draw[bd, orange!50!black] (135:\Rc) -- (0,0) -- (30:\Rc);
\draw[bd, orange!50!black, dotted] (30:\Rc) -- (30:\Rc+0.5);
\draw[bd, orange!50!black, dotted] (135:\Rc) -- (135:\Rc+0.5);
 
\draw[gray, dash pattern=on 1pt off 2pt] (30:\Rc) arc (30:135:\Rc);
\draw[thin] (30:0.45) arc (30:135:0.45);
\node[font=\small] at (82:0.68) {$\theta_{0}$};
 
\fill (0,0) circle (1.7pt);
\node[below=3pt] at (0,0) {\footnotesize $x_0=0$};
 
\node at (-0.3,1.75) {$D$};
\node at (82:3.15) {$D_0$};
\node[blue!60!black] at (-1.55,0.4) {$\partial D$};
\path (0,0) -- (30:\Rc) node[pos=0.74, sloped, below=2pt, orange!50!black, font=\small] {\footnotesize $\partial D_0$ = tangent rays of $\partial D$ at $x_0$};
\end{tikzpicture}

\captionsetup{width=1.0\linewidth} 
\caption{\label{fig:blowup-domain} Schematic illustration, in the case $n=2$, of the domain $D$ and its blow-up limit $D_0$.}
\end{figure}
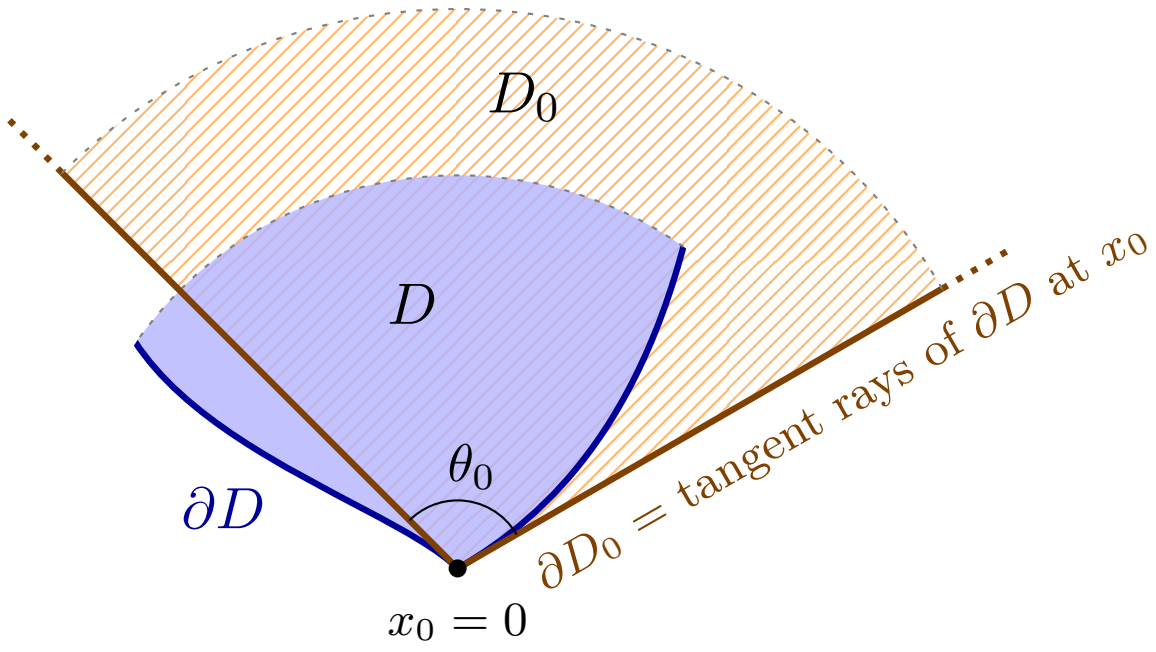

We introduce the blow-up sequence at $x_0=0$ by setting
\begin{equation*}
u_r(x) = \frac{w(rx)}{r^{m+b}}.
\end{equation*}
Formally passing to the limit as $r\rightarrow 0_+$, we expect $u_r$ to converge to a homogeneous function $v$ of degree $m+b$ satisfying the blow-up equation 
\begin{equation*}
\begin{aligned} 
&\mathcal{L} v = -(\nabla\cdot B\nabla H)\chi_{D_{0}} + \overbrace{(B\nabla H\cdot\nu_{0})\lfloor_{\partial D_{0}}}^{\text{Bernoulli condition}} \\ 
& v|_{\mathbb{R}^{n}\setminus\overline{D_{0}}}=0, 
\end{aligned}
\end{equation*} 
with 
\begin{equation*}
\mathcal{L} v = \left\{\begin{aligned}
& \nabla\cdot(({\rm Id}+B)\nabla v) && \text{if $b=0$,} \\ 
& \Delta v && \text{if $b>0$,}
\end{aligned}\right.  
\end{equation*} 
where, at a point admitting a tangent cone, $D_0$ denotes that cone (see \Cref{fig:blowup-domain}), and $\nu_0$ denotes the outer unit normal to $\partial D_0$. In the limiting problem, the contribution from $\rho-1$ is of higher order, whereas the Bernoulli condition may persist.

\subsubsection{The case $b = p+2$: mixed problem\label{sec:critical-b}} 

In this case, both contributions have the same nominal scaling order and may survive in the limit, giving a mixed problem. We do not discuss this case here.

\subsection{Planar scattering by corners\label{sec:planar-scattering}}

To further illustrate the main ideas behind our free boundary methods, we focus on the two-dimensional case, identifying $\mathbb{R}^{2}$ with $\mathbb{C}$ for convenience. 

\subsubsection{The obstacle problem case\label{sec:obstacle-case}} 

Suppose that $p=\deg(\eta)=0$, so that $\eta$ is a nonzero constant, and that $b>2$. In this case, after normalizing constants, the blow-up equation takes the form
\begin{equation*}
-\Delta v = H\chi_{\{v\neq0\}} \text{ in $\mathbb{R}^2$}.
\end{equation*}
Here $H$ is a homogeneous harmonic polynomial of degree $m$. In addition, $v$ is known to be homogeneous of degree $m+2$, so $\{ v \neq 0 \}$ is a conic set.

The following basic result gives a classification of blow-up solutions.

\begin{theorem}[\cite{SS25}] \label{thm:classification}
Let $S$ be a sector in $\mathbb{R}^2$ with vertex at the origin, and let
$H$ be a harmonic homogeneous polynomial of degree $m \ge 0$. Suppose that
$v$ satisfies
\[
\Delta v = H\not\equiv0 \text{ in $S$}, \quad v|_{\partial S} = \nabla v \cdot \nu|_{\partial S} = 0. 
\]
Then $S$ is a half plane. 
\end{theorem}

\begin{proof}
Taking real parts we may assume that $H$ is real, harmonic and homogeneous of degree $m$. Thus 
\[
H(re^{\mathbf{i}\theta}) = r^m h(\theta), \quad h = a e^{\mathbf{i}m\theta} + \bar{a} e^{-\mathbf{i}m \theta}
\]
for some $a \in \mathbb{C} \setminus \{0\}$. 
Even if we did not know that $v$ is homogeneous, we can prove this. Since $H$ is homogeneous of degree $m$, the function $x\mapsto v(rx)/r^{m+2}$ solves the same problem for every $r>0$. By uniqueness for the Cauchy problem (Holmgren's theorem), $v(x) = v(rx)/r^{m+2}$ for $r > 0$, so $v$ is homogeneous of degree $m+2$. 

Let $S = \{ 0 < \theta < \alpha \}$ where $\alpha \in (0,2\pi)$. The equation reduces to the overdetermined problem 
\begin{equation} 
w'' + (m+2)^2 w = h \text{ in $(0, \alpha)$} \label{eq:eig-w}
\end{equation} 
with $w(0) = w'(0) = 0$ and $w(\alpha) = w'(\alpha) = 0$. 

\medskip 

\noindent\textbf{Case 1:} If $m=0$, then $h=h_{0}\neq0$ and 
\begin{equation*}
w(\theta)=h_{0}(1-\cos2\theta)/4 
\end{equation*}
is the unique solution to \eqref{eq:eig-w} and $w(0) = w'(0) = 0$, so $w(\alpha)=0$ gives $\alpha=\pi$, i.e. $S$ is a half-plane. 

\medskip 

\noindent\textbf{Case 2:} Otherwise, if $m\ge1$, multiplying the equation by $e^{\mathbf{i}(m+2)\theta}$ and integrating by parts, we get 
\[
\int_0^{\alpha} h e^{\mathbf{i}(m+2)\theta} \,d\theta = 0.
\]
Inserting the form of $h$ yields 
\begin{equation} 
a \frac{e^{\mathbf{i}(2m+2)\alpha} -1}{(2m+2)\mathbf{i}} + \bar{a} \frac{e^{2\mathbf{i}\alpha}-1}{2\mathbf{i}} = 0. \label{eq:sector-proof}
\end{equation} 
Suppose, for the sake of contradiction, that $\alpha\neq\pi$. Then $\omega:=e^{2\mathbf{i}\alpha}\neq 1$. 
Dividing \eqref{eq:sector-proof} by $e^{2\mathbf{i}\alpha}-1$, we get 
\[
a(1+\omega + \ldots + \omega^m) = -(m+1) \bar{a}.
\]
Taking absolute values and using $|\omega| = 1$,
\begin{equation*} 
\begin{aligned}
& (m+1)|a| = |a|\,\left|1 + \omega + \cdots + \omega^m\right| \\ 
&\quad < |a|\,(1 + 1 + \cdots + 1) = (m+1)|a| ,
\end{aligned}
\end{equation*} 
where the inequality is strict because $m \ge 1$ and $\omega \ne 1$,
so the unit vectors $1$ and $\omega$ are not equal
(equality in the triangle inequality would force $\omega^k = 1$ for all $k$). 
This is a contradiction, so $\omega=1$ and $S$ is a half-plane.
\end{proof}

\begin{figure}

\begin{tikzpicture}[scale=0.75, line cap=round]
  \def\RD{3.9}   
  \def\Rd{2.9}   
  \def\L{4.0}    
 
  \fill[pattern=north east lines, pattern color=hatchc]
    (\RD,0) arc[start angle=0, end angle=180, radius=\RD] -- cycle;
  \draw[gray, densely dotted] (\RD,0) arc[start angle=0, end angle=180, radius=\RD];
  \node at (0.9,3.3) {$D_0$};
 
  \coordinate (Dl) at (192:\Rd);
  \coordinate (Dr) at (14:\Rd);
  \fill[Dfill, opacity=0.9]
    (Dl) .. controls (-1.5,-0.2) and (-0.7,0) .. (0,0)
         .. controls (0.9,0) and (2.0,0.15) .. (Dr)
         arc[start angle=14, end angle=192, radius=\Rd] -- cycle;
  \draw[gray, densely dotted] (Dr) arc[start angle=14, end angle=192, radius=\Rd];
  \draw[Dbdry, very thick]
    (Dl) .. controls (-1.5,-0.2) and (-0.7,0) .. (0,0)
         .. controls (0.9,0) and (2.0,0.15) .. (Dr);
  \node at (-0.6,1.5) {$D$};
  \node[Dbdry] at (-1.75,-0.78) {$\partial D$};
 
  \draw[rayc, very thick] (-\L,0) -- (\L,0);
  \draw[rayc, very thick, dotted] (\L,0) -- (\L+0.6,0);
  \draw[rayc, very thick, dotted] (-\L,0) -- (-\L-0.6,0);
  \node[rayc, below right, font=\small, align=left, inner sep=2pt] at (1.3,-0.05)
    {$\partial D_0 = $ tangent line\\ of $\partial D$ at $x_0$};
 
  \draw (0.45,0) arc[start angle=0, end angle=180, radius=0.45];
  \node at (0,0.75) {$\theta_0=\pi$};
 
  \fill (0,0) circle[radius=1.6pt];
  \node[below] at (0.1,-0.05) {$x_0=0$};
\end{tikzpicture}

\captionsetup{width=1.0\linewidth} 
\caption{\label{fig:blowup-domain-half-space} Schematic illustration, in the case $n=2$, of the domain $D$ and its blow-up limit $D_0$ which is a half-space.}
\end{figure}
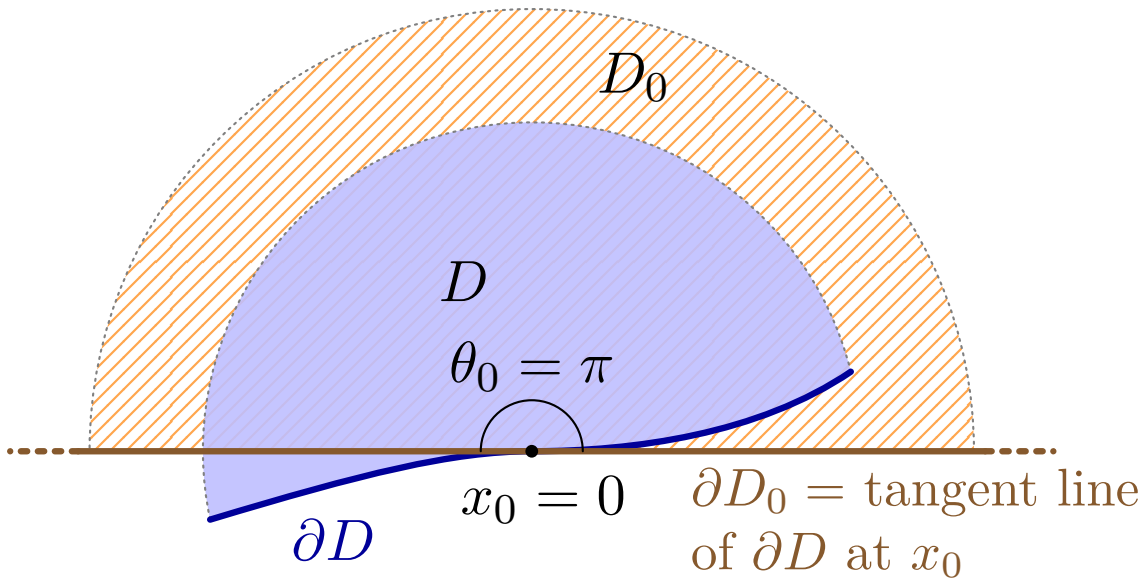

This characterization rules out tangent sectors of opening angles different from $\pi$, whenever a blow-up satisfying the above overdetermined problem has been obtained. The tangent sector must instead have the half space geometry illustrated in \Cref{fig:blowup-domain-half-space}.
A precise statement can be found in \cite{KSS26}: under these assumptions, a corner of $\partial D$ at $x_0$ always produces a nonzero scattered wave. This parallels the result of Bl{\aa}sten, P{\"a}iv{\"a}rinta and Sylvester~\cite{BPS}, obtained there by complex geometrical optics.

\subsubsection{The Bernoulli problem case\label{sec:Bernoulli-problem-case}} 

For simplicity, suppose that $B\equiv c_{0}{\rm Id}$ for some $c_{0}\neq0$ (so that $b=0$). In this case, the blow-up equation becomes 
\begin{equation}
\Delta v = \frac{c_{0}}{1+c_{0}}\nu_{0}\cdot\nabla H\lfloor_{\partial D_{0}} ,\quad v|_{\mathbb{R}^{2}\setminus\overline{D_{0}}}=0. \label{eq:degenerate-Bernoulli}
\end{equation}
We may assume without loss of generality that $D_0$ has the form 
\begin{equation*}
D_{0} = \left\{ re^{\mathbf{i}\theta} : r>0,\ 0<\theta<\theta_{0} \right\} 
\end{equation*}
for some $\theta_{0}\in(0,2\pi)$. 
Write 
\begin{equation*}
H(re^{\mathbf{i}\theta}) = \alpha_{1} r^{m}e^{-\mathbf{i}m\theta} + \alpha_{2}r^{m}e^{\mathbf{i}m\theta}. 
\end{equation*} 
One can verify that 

\begin{equation*}
v(re^{\mathbf{i}\theta}) = \mathbf{i}\frac{c_{0}(\alpha_{1}-\alpha_{2})}{1+c_{0}}r^{m} \sin(m\theta)
\end{equation*} 
is the unique solution to 
\begin{equation}
\begin{aligned}
&\Delta v = \frac{c_{0}}{1+c_{0}}\nu_{0}\cdot\nabla H\lfloor_{\partial D_{0}} ,\\ 
& v|_{\theta=0}=0 ,\quad \partial_{\theta}v|_{\theta=0}=-\frac{c_{0}}{1+c_{0}}\partial_{\theta}H|_{\theta=0}. 
\end{aligned} \label{eq:Bernoulli-1}
\end{equation}
Here we assume $m \ge 1$, which is the same as $u^{\rm inc}(x_0) = 0$.
If instead $m = 0$, then $H$ is constant, so $\nabla H \equiv 0$, the
right-hand side of \eqref{eq:degenerate-Bernoulli} vanishes, and the Bernoulli term does not appear at this order.

Suppose that $v \not\equiv 0$, i.e., $\alpha_1 \neq \alpha_2$, and that
$\mathbb{R}^2 \setminus \overline{D_0}$ has nonempty interior. Then the
conditions 
\begin{equation*}
v|_{\theta=\theta_0}=0 ,\quad \partial_\theta v|_{\theta=\theta_0}= -\frac{c_{0}}{1+c_{0}}\partial_{\theta}H|_{\theta=\theta_{0}}  
\end{equation*}
hold if and only if $\sin(m\theta_0) = 0$, that is,
$\theta_0 \in \frac{\pi}{m}\mathbb{Z}$. Consequently, if
$\theta_0 \in (0,2\pi) \setminus \pi\mathbb{Q}$, the blow-up limit must
vanish identically. 

On the other hand, the nondegeneracy estimate \cite{KSS26} shows that the rescalings $u_r$ do not converge to zero, so the blow-up limit is nontrivial. Hence $\partial D$ cannot have a corner at $x_0$ with opening angle outside $\pi\mathbb{Q}$. 
This is consistent with the example in
\Cref{sec:corner}, where every corner has an opening angle in $\pi\mathbb{Q}$.

\subsection{Additional results}

\subsubsection{The higher-dimensional case: edge singularities}

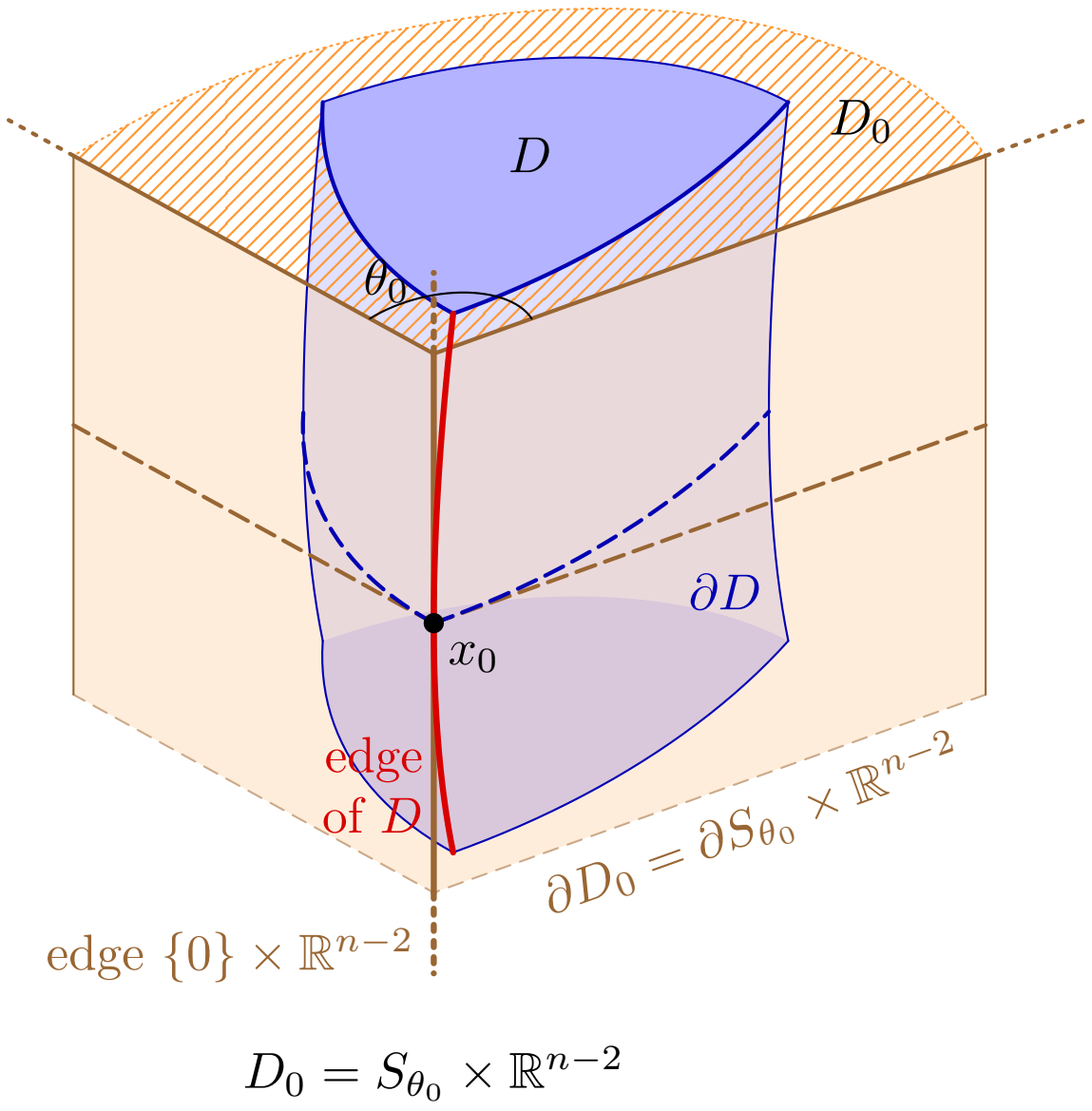
\begin{figure}[H] 

\begin{tikzpicture}[
    x={(-0.30cm,-0.62cm)}, y={(1cm,0cm)}, z={(0cm,1cm)},
    scale=1.25, line join=round, line cap=round]
 
  \pgfmathsetmacro{\pa}{125}   
  \pgfmathsetmacro{\pb}{235}   
  \pgfmathsetmacro{\R}{3.1}    
  \pgfmathsetmacro{\h}{1.5}    
  \pgfmathsetmacro{\L}{2.3}    
  \pgfmathsetmacro{\dl}{9}     
  \pgfmathsetmacro{\c}{0.16}   
  \pgfmathsetmacro{\aL}{\pa+\dl*\L}
  \pgfmathsetmacro{\bL}{\pb-\dl*\L}
  \def\ex(#1){-\c*(#1)*(#1)}
 
  \colorlet{Dcol}{blue!70!black}
  \colorlet{Ecol}{brown!80!black}
 
  \draw[Ecol!60, densely dashed, thin]
     ({\R*cos(\pa)},{\R*sin(\pa)},-\h) -- (0,0,-\h)
     -- ({\R*cos(\pb)},{\R*sin(\pb)},-\h);
 
  \fill[blue!30, opacity=0.6]
    plot[variable=\s, domain=0:\L, samples=25]
      ({\ex(-\h)+\s*cos(\pa+\dl*\s)},{\s*sin(\pa+\dl*\s)},-\h)
    -- plot[variable=\f, domain=\aL:\bL, samples=40]
      ({\ex(-\h)+\L*cos(\f)},{\L*sin(\f)},-\h)
    -- plot[variable=\s, domain=\L:0, samples=25]
      ({\ex(-\h)+\s*cos(\pb-\dl*\s)},{\s*sin(\pb-\dl*\s)},-\h) -- cycle;
 
  \foreach \p/\sg in {\pa/1,\pb/-1}{
    \fill[blue!35, opacity=0.25]
      plot[variable=\s, domain=0:\L, samples=25]
        ({\ex(-\h)+\s*cos(\p+\sg*\dl*\s)},{\s*sin(\p+\sg*\dl*\s)},-\h)
      -- plot[variable=\t, domain=-\h:\h, samples=25]
        ({\ex(\t)+\L*cos(\p+\sg*\dl*\L)},{\L*sin(\p+\sg*\dl*\L)},\t)
      -- plot[variable=\s, domain=\L:0, samples=25]
        ({\ex(\h)+\s*cos(\p+\sg*\dl*\s)},{\s*sin(\p+\sg*\dl*\s)},\h)
      -- plot[variable=\t, domain=\h:-\h, samples=25]
        ({\ex(\t)},0,\t) -- cycle;
  }
  \fill[blue!25, opacity=0.2]
    plot[variable=\f, domain=\aL:\bL, samples=40]
      ({\ex(-\h)+\L*cos(\f)},{\L*sin(\f)},-\h)
    -- plot[variable=\t, domain=-\h:\h, samples=25]
      ({\ex(\t)+\L*cos(\bL)},{\L*sin(\bL)},\t)
    -- plot[variable=\f, domain=\bL:\aL, samples=40]
      ({\ex(\h)+\L*cos(\f)},{\L*sin(\f)},\h)
    -- plot[variable=\t, domain=\h:-\h, samples=25]
      ({\ex(\t)+\L*cos(\aL)},{\L*sin(\aL)},\t) -- cycle;
 
  \foreach \p in {\pa,\pb}{
    \fill[orange!40, opacity=0.35]
      (0,0,-\h) -- ({\R*cos(\p)},{\R*sin(\p)},-\h)
      -- ({\R*cos(\p)},{\R*sin(\p)},\h) -- (0,0,\h) -- cycle;
    \draw[Ecol, thin]
      ({\R*cos(\p)},{\R*sin(\p)},-\h) -- ({\R*cos(\p)},{\R*sin(\p)},\h);
    \draw[Ecol, thick, dotted]
      ({\R*cos(\p)},{\R*sin(\p)},\h) -- ({1.18*\R*cos(\p)},{1.18*\R*sin(\p)},\h);
  }
 
  \fill[pattern=north east lines, pattern color=orange!80]
    (0,0,\h) -- ({\R*cos(\pa)},{\R*sin(\pa)},\h)
    -- plot[variable=\f, domain=\pa:\pb, samples=40]
       ({\R*cos(\f)},{\R*sin(\f)},\h) -- cycle;
  \draw[orange!80, densely dotted]
    plot[variable=\f, domain=\pa:\pb, samples=40] ({\R*cos(\f)},{\R*sin(\f)},\h);
 
  \fill[blue!30]
    plot[variable=\s, domain=0:\L, samples=25]
      ({\ex(\h)+\s*cos(\pa+\dl*\s)},{\s*sin(\pa+\dl*\s)},\h)
    -- plot[variable=\f, domain=\aL:\bL, samples=40]
      ({\ex(\h)+\L*cos(\f)},{\L*sin(\f)},\h)
    -- plot[variable=\s, domain=\L:0, samples=25]
      ({\ex(\h)+\s*cos(\pb-\dl*\s)},{\s*sin(\pb-\dl*\s)},\h) -- cycle;
  \foreach \p/\sg in {\pa/1,\pb/-1}
    \draw[Dcol, thick]
      plot[variable=\s, domain=0:\L, samples=25]
        ({\ex(\h)+\s*cos(\p+\sg*\dl*\s)},{\s*sin(\p+\sg*\dl*\s)},\h);
  \draw[Dcol]
    plot[variable=\f, domain=\aL:\bL, samples=40]
      ({\ex(\h)+\L*cos(\f)},{\L*sin(\f)},\h);
  \foreach \p/\sg in {\pa/1,\pb/-1}
    \draw[Dcol, thin]
      plot[variable=\s, domain=0:\L, samples=25]
        ({\ex(-\h)+\s*cos(\p+\sg*\dl*\s)},{\s*sin(\p+\sg*\dl*\s)},-\h);
 
  \foreach \f in {\aL,\bL}
    \draw[Dcol, thin] plot[variable=\t, domain=-\h:\h, samples=25]
      ({\ex(\t)+\L*cos(\f)},{\L*sin(\f)},\t);
 
  \foreach \p in {\pa,\pb}
    \draw[Ecol, thick] (0,0,\h) -- ({\R*cos(\p)},{\R*sin(\p)},\h);
 
  \foreach \p in {\pa,\pb}
    \draw[Ecol, thick, dash pattern=on 4pt off 2pt]
      (0,0,0) -- ({\R*cos(\p)},{\R*sin(\p)},0);
  \foreach \p/\sg in {\pa/1,\pb/-1}
    \draw[Dcol, thick, dash pattern=on 4pt off 2pt]
      plot[variable=\s, domain=0:\L, samples=25]
        ({\ex(0)+\s*cos(\p+\sg*\dl*\s)},{\s*sin(\p+\sg*\dl*\s)},0);
 
  \draw[Ecol, very thick] (0,0,-\h) -- (0,0,\h);
  \draw[Ecol, very thick, dotted] (0,0,\h) -- (0,0,\h+0.45);
  \draw[Ecol, very thick, dotted] (0,0,-\h) -- (0,0,-\h-0.45);
  \draw[red!85!black, very thick]
    plot[variable=\t, domain=-\h:\h, samples=40] ({\ex(\t)},0,\t);
 
  \draw[black]
    plot[variable=\f, domain=\pa:\pb, samples=30]
      ({0.55*cos(\f)},{0.55*sin(\f)},\h);
  \node[font=\small] at ({0.8*cos(215)},{0.8*sin(215)},\h) {$\theta_0$};
 
  \fill (0,0,0) circle (1.6pt);
  \node[below right, font=\small, xshift=-1pt] at (0,0,0) {$x_0$};
 
  \node[font=\small] at ({\ex(\h)+0.62*\L*cos(180)},{0.62*\L*sin(180)},\h) {$D$};
  \node[font=\small] at ({0.88*\R*cos(140)},{0.88*\R*sin(140)},\h) {$D_0$};
  \node[red!85!black, font=\small, left, align=right] at ({\ex(-1.0)},0,-1.0) {edge\\of $D$};
  \node[Dcol, font=\small] at ({\ex(-0.6)+0.75*\L*cos(\aL-12)},{0.75*\L*sin(\aL-12)},-0.6) {$\partial D$};
  \path (0,0,-\h) -- ({\R*cos(\pa)},{\R*sin(\pa)},-\h)
    node[pos=0.55, sloped, below, Ecol, font=\small]
    {$\partial D_0 = \partial S_{\theta_0}\times\mathbb{R}^{n-2}$};
  \node[Ecol, font=\small, anchor=east]
    at (0,0,-\h-0.35) {edge $\{0\}\times\mathbb{R}^{n-2}$\ };
  \node[font=\small, anchor=north] at (0,0,-\h-0.75)
    {$D_0 = S_{\theta_0}\times\mathbb{R}^{n-2}$};
\end{tikzpicture}

\captionsetup{width=1.0\linewidth} 
\caption{\label{fig:blowup-domain-n3} Schematic illustration, in the case $n=3$, of the domain $D$ and its blow-up limit $D_0$.}
\end{figure}

Near an edge point (see \cite[Definition~1.3]{KSS26} for a precise definition), there exists a $C^1$ change of coordinates, whose derivative at the edge point is a rotation, that maps $D$ locally onto 
\begin{equation*}
D_{0}=S_{\theta_{0}}\times\R^{n-2}, 
\end{equation*}
where 
\begin{equation*}
S_{\theta_{0}} = \left\{ re^{\mathbf{i}\theta} : r>0,\ 0<\theta<\theta_{0} \right\}. 
\end{equation*}
The domain $D_0$ is the blow-up limit of $D$ at the edge point, see \Cref{fig:blowup-domain-n3} for an illustration in the case $n=3$. Thus, the theorems address a specific class of local edge geometries rather than arbitrary conical singularities. 
For edge points of this type, \cite[Theorems~1.6 and 1.9]{KSS26} give the
higher-dimensional counterpart of the corner results in \Cref{sec:planar-scattering}.

\subsubsection{The nondegenerate Bernoulli problem case} 

Note that the Bernoulli problem \eqref{eq:degenerate-Bernoulli} is degenerate whenever $m\geq 2$. In the nondegenerate case, however, we can obtain stronger conclusions: not only can we rule out corners on the boundary of a non-scattering domain, but we can also establish boundary regularity. In this setting, classical techniques based on positivity, nondegeneracy, boundary Harnack principles, mean value theorems, and monotonicity formulas become available. 

We showed in \cite[Theorem 1.1]{KSS24} that, under suitable mild assumptions, if there exists a constant $c>0$ such that either
\begin{equation*}
g\geq c\quad\text{a.e. on $\partial D$ near $x_0$,} 
\end{equation*}
or $g\leq -c$ there, with both inequalities understood in the sense of surface measure, then the following holds: if the medium is non-scattering for some incident field, then $\partial D$ is of class $C^{1,\alpha}$ near $x_0$ for some $\alpha>0$. Moreover, combining this result with that of Cakoni, Vogelius, and Xiao \cite{CVX}, we can obtain higher regularity of $\partial D$ when the coefficients possess correspondingly higher regularity.

\section{Conclusion and outlook}

Our results in \Cref{sec:obstacle-case,sec:Bernoulli-problem-case} complement earlier work on scattering by corners, particularly those originating from Bl{\aa}sten, P{\"a}iv{\"a}rinta, and Sylvester \cite{BPS}, whose approach relies on complex geometrical optics solutions and Laplace transforms. In contrast, free boundary methods reveal a different source of rigidity: an invisible interface must satisfy stringent geometric constraints imposed by a local PDE. 

The examples and results in this note illustrate how the geometry of a non-scattering inclusion depends on the associated free boundary problem. While certain obstacle type problems exclude corners, the Bernoulli type problems may admit them.

Several fundamental questions remain. In higher dimensions, our
discussion of edge singularities concerns cones with a product
structure. A broader problem is to classify general conical
geometries that may arise in non-scattering configurations.

Perhaps an even more challenging question is how to pass from the
classification of global solutions to local regularity of the
interface. Although results of this nature are available in certain
nondegenerate settings, much remains to be understood when the
forcing terms vanish or change sign. The mixed obstacle-Bernoulli
problem in \Cref{sec:critical-b} provides another direction for
investigation.

These questions call for the development of new free boundary
techniques, including growth and nondegeneracy estimates,
monotonicity formulas, and quantitative methods for controlling
the convergence of blow-ups.

Thus, the interaction between inverse scattering and free boundary theory is beneficial to both fields. While inverse scattering provides new mathematical problems that motivate further developments in free boundary theory, the latter offers techniques and mathematical tools that may help address outstanding problems in scattering theory.

\section*{AI declaration}

AI tools (ChatGPT Astra~6.1 and Claude Opus~5.5) were used for  creating most of the images, improving language style, rephrasing some statements and for several proofreading rounds.

\section*{Acknowledgments}

Kow was supported by the National Science and Technology Council of Taiwan (NSTC 115-2628-M-004-001) and by the National Center for Theoretical Sciences of Taiwan. 
Salo was partly supported by the Research Council of Finland (FAME Flagship, grant 359208) and by the European Research Council (ERC AdG
101266232, NETCaP).
Shahgholian was supported by Swedish Research Council (grant no 2025-03740). 
Views and opinions expressed are those of the authors only and do not necessarily reflect those of the European Union or the other funding organizations. 
Neither the European Union nor the granting
authority can be held responsible for them.

\end{document}